\documentclass{birkjour}

\usepackage{mathrsfs}
\usepackage{enumerate}
\usepackage{comment}
\usepackage{amsmath,amssymb}
\usepackage[colorlinks=true, linkcolor=blue, citecolor=blue]{hyperref}

\newtheorem{theorem}{Theorem}[section]
\newtheorem{corollary}[theorem]{Corollary}
\newtheorem{lemma}[theorem]{Lemma}
\newtheorem{proposition}[theorem]{Proposition}
\theoremstyle{definition}

\theoremstyle{remark}

\newtheorem{example}[theorem]{Example}
\numberwithin{equation}{section}

\newcommand{\BX}{\mathcal{B}(X)}
\newcommand{\F}{\mathcal{F}(X)}
\newcommand{\Fone}{\mathcal{F}_{1}(X)}
\newcommand{\Ftwo}{\mathcal{F}_{2}(X)}
\newcommand{\None}{\mathcal{N}_{1}(X)}

\newcommand{\C}{\mathbb{C}}
\newcommand{\PX}{\mathbb{P}(X)}
\newcommand{\PXs}{\mathbb{P}(X^{*})}
\newcommand{\ran}{\operatorname{ran}}
\newcommand{\rank}{\operatorname{rank}}
\newcommand{\spn}{\operatorname{span}}

\newcommand{\Id}{I}
\newcommand{\ot}{\otimes}
\newcommand{\asc}{\alpha}
\newcommand{\dsc}{\beta}

\begin{document}

\title[Ascent and descent of Jordan products]{Maps preserving the ascent or the descent of Jordan products of operators}

%----------Author 1
\author[M. Bouchangour]{Mohammed Bouchangour}

\address{
LIABM Laboratory, Department of Mathematics \\
Faculty of Sciences, Mohammed First University\\
 60000 Oujda, Morocco
}

\email{m.bouchangour@ump.ac.ma}

%----------Author 2
\author[S. Elouazzani]{Sofiane Elouazzani}
\address{
LIABM Laboratory, Department of Mathematics \\
Faculty of Sciences, Mohammed First University\\
 60000 Oujda, Morocco
}

\email{s.elouazzani@ump.ac.ma}

%----------Author 3
\author[S. Saber]{Somaya Saber}
\address{Department of Mathematics, École Normale Supérieure (ENS),\\ Mohammed V University\\ Rabat, Morocco}
\email{s.saber@ump.ac.ma}



\date{}

%%% ----------------------------------------------------------------------

\begin{abstract}
We characterize the maps on the algebra of all bounded linear operators on an infinite-dimensional complex Banach space whose range contains all operators of rank at most two and which preserve the ascent or the descent of the Jordan product of operators. 
\end{abstract}

% ----------------------------------------------------------------------
\maketitle

%%%%%%%%%%%%%%%%%%%%%%%%%%%%%%%%%%%%%%%%%%%%%%%%%%%%

\section{Introduction}\label{sec:intro}

Throughout, $X$ is an infinite-dimensional complex Banach space with dual $X^{*}$, and $\BX$ is the algebra of all bounded linear operators on $X$. The \emph{ascent} $\asc(T)$ and the \emph{descent} $\dsc(T)$ of $T\in\BX$ are the least integers $n\ge0$ such that $\ker T^{n}=\ker T^{n+1}$ and $\ran T^{n}=\ran T^{n+1}$, respectively, where $T^{0}=\Id$ and $\inf\emptyset=\infty$. These indices go back to Riesz \cite{Riesz} and are basic tools in Fredholm and local spectral theory; see \cite{Aiena,TL}. Assertions valid for both indices are stated with the letter $\theta\in\{\asc,\dsc\}$.

We shall freely use the following elementary facts. Clearly, $\asc(T)=0$ if and only if $T$ is injective, $\dsc(T)=0$ if and only if $T$ is surjective, $\asc(0)=\dsc(0)=1$, and $\theta(\lambda T)=\theta(T)$ for every $\lambda\in\C\setminus\{0\}$. If $\ker T^{n}=\ker T^{n+1}$, then $\ker T^{m}=\ker T^{m+1}$ for all $m\ge n$, and similarly for ranges. If $\asc(T)$ and $\dsc(T)$ are both finite, then they are equal \cite[Theorem~3.3]{Aiena}. If $T$ is nilpotent of nilindex $m\ge1$, then $\asc(T)=\dsc(T)=m$; in particular, $\theta(N)=2$ whenever $N^{2}=0\neq N$.  If $X=X_{1}\oplus X_{2}$ with closed $T$-invariant subspaces $X_{1},X_{2}\neq\{0\}$, then $\theta(T)=\max\{\theta(T|_{X_{1}}),\theta(T|_{X_{2}})\}$. Finally, an algebraic operator is injective if and only if it is surjective, if and only
if it is invertible; if, moreover, $0$ is a simple root of its minimal polynomial, then $\ker T^{2}=\ker T$ and $\ran T^{2}=\ran T$.

Preserver problems ask for the maps on an operator algebra that leave a given quantity, property or relation invariant; we refer to the monograph   \cite{Molnar}. Much recent work concerns maps that preserve a property of products, and in particular of Jordan products, of operators; see, e.g., \cite{BM,ES,ZH}. For the ascent and the descent, Bendaoud and Sarih \cite{BS} described the surjective additive preservers; for the descent, their description contains a second alternative, built on the adjoint, which can occur only on reflexive spaces and which is excluded when $\BX$ contains a left or right invertible operator that is not invertible \cite[Theorem~3.2]{BS}. Hosseinzadeh and Petek determined the surjective maps $\varphi$ on $\BX$ such that $\theta(\varphi(T)\varphi(S))=\theta(TS)$ for all $T,S$ \cite{HP1}, or $\theta(\varphi(T)\varphi(S)\varphi(T))=\theta(TST)$ for all $T,S$ \cite{HP2}. In the infinite-dimensional part of \cite{HP1}, $\varphi(\Id)$ is assumed to be surjective when $\theta=\asc$ and injective when $\theta=\dsc$. No such assumption appears in \cite{HP2}, but there the conclusion again admits, on reflexive spaces, a second alternative built on the adjoint. Marzouki and Souilah \cite{MS} recently removed the assumption on $\varphi(\Id)$ from \cite{HP1} and replaced the surjectivity of $\varphi$ by the condition that its range contain all operators of rank at most two.  

In this paper we consider maps $\varphi:\BX\to\BX$ whose range contains the set $\Ftwo$ of all operators of rank at most two and which satisfy 
\begin{equation}\label{eq:main}
\theta\bigl(\varphi(T)\circ\varphi(S)\bigr)=\theta(T\circ S)\qquad(T,S\in\BX),
\end{equation}
where $T\circ S=TS+ST$ is the Jordan product. No assumption is made on $\varphi(\Id)$.

\begin{theorem}\label{thm:main}
Let $\varphi:\BX\to\BX$ be a map whose range contains $\Ftwo$. Then $\varphi$ satisfies \eqref{eq:main} with $\theta=\asc$ if and only if there exist an invertible bounded linear or conjugate-linear operator $A:X\to X$ and a map $k:\BX\to\C\setminus\{0\}$ such that
\begin{equation}\label{eq:form}
\varphi(T)=k(T)\,ATA^{-1}\qquad(T\in\BX).
\end{equation}
\end{theorem}

\begin{theorem}\label{thm:desc}
Let $\varphi:\BX\to\BX$ be a map whose range contains $\Ftwo$. If $\varphi$ satisfies \eqref{eq:main} with $\theta=\dsc$, then there exists a map $k:\BX\to\C\setminus\{0\}$ such that either
\begin{enumerate}[\rm(i)]
\item there exists an invertible bounded linear or conjugate-linear operator $A:X\to X$ such that $\varphi(T)=k(T)\,ATA^{-1}$ for all $T\in\BX$, or
\item there exists an invertible bounded linear or conjugate-linear operator $C:X^{*}\to X$ such that $\varphi(T)=k(T)\,CT^{*}C^{-1}$ for all $T\in\BX$.
\end{enumerate}
The case {\rm(ii)} occurs only if $X$ is reflexive. Furthermore, if $\BX$ contains a non-invertible operator which is bounded below or surjective, then the case {\rm(ii)} cannot occur.
\end{theorem}

This paper is organized as follows. Section \ref{sec:prelim} collects facts on ascent and descent, Section \ref{sec:jordan} characterizes several classes of operators by means of Jordan products, Section \ref{sec:sim} deals with rank-one nilpotents, Section
\ref{sec:proof} contains the proofs of Theorems \ref{thm:main} and \ref{thm:desc}.

We end this introduction with two examples. The first shows that the function $k$ in Theorems \ref{thm:main} and \ref{thm:desc} cannot be replaced by a constant, and the second that the range condition in these theorems cannot be omitted.

\begin{example}\label{ex:k}
Let $\varphi(T)=\|T\|\,T$ for $T\in\BX$. Then $\varphi$ is a bijection of $\BX$, with inverse $S\mapsto\|S\|^{-1/2}S$ on $\BX\setminus\{0\}$, and $\varphi(T)\circ\varphi(S)=\|T\|\,\|S\|\,(T\circ S)$. Hence $\theta(\varphi(T)\circ\varphi(S))=\theta(T\circ S)$ for both indices. Thus $\varphi$ has the form \eqref{eq:form} with $A=\Id$, $k(T)=\|T\|$ for $T\neq0$ and $k(0)=1$. However, $\varphi(T)=c\,ATA^{-1}$ $(T\in\BX)$ holds for no $c\in\C^{*}$ and no $A$: for $T=\Id$ and $T=2\Id$ it would give $\Id=c\Id$
and $4\Id=2c\Id$. Hence $k$ cannot be replaced by a constant in Theorems \ref{thm:main} and \ref{thm:desc}.
\end{example}

\begin{example}\label{ex:range}
Suppose that $X=X_{1}\oplus X_{2}$, where $X_{1}$ and $X_{2}\neq\{0\}$ are closed subspaces and $V$ is an isomorphism of $X$ onto $X_{1}$ (e.g., $X\cong X\oplus X$, or $X$ is isomorphic to its hyperplanes). Let $P$ be the projection onto $X_{1}$ along $X_{2}$, and let $\varphi(T)=VTV^{-1}P+\Id-P$ for $T\in\BX$. Then $\varphi(T)\varphi(S)=VTSV^{-1}P+\Id-P$, so that $$\varphi(T)\circ\varphi(S)=V(T\circ S)V^{-1}P+2(\Id-P)\qquad(T,S\in\BX).$$ 
This operator equals $V(T\circ S)V^{-1}$ on $X_{1}$ and $2\Id$ on $X_{2}$, and Lemma \ref{lem:adj}(c) gives
$\theta(\varphi(T)\circ\varphi(S))=\max\{\theta(T\circ S),0\}=\theta(T\circ S)$ for both indices. However, $\varphi(0)=\Id-P\neq0$, whereas every map as in Theorems \ref{thm:main} and \ref{thm:desc} sends $0$ to $0$. Here the range of $\varphi$ contains no nilpotent operator, since each $\varphi(T)$ is the identity on $X_{2}$. Hence, at least on such spaces, the range condition
cannot be omitted; compare \cite[Example~1]{HP1}.
\end{example}

%%%%%%%%%%%%%%%%%%%%%%%%%%%%%%%%%%%%%%%%%%%%%%%%%%%%%%%%%%%%%%%%%%%%%%%%%%%%
\section{Preliminaries}\label{sec:prelim}

For $x\in X$ and $f\in X^{*}$, $x\ot f$ denotes the operator $y\mapsto f(y)x$. Every rank-one operator has this form, and $x\ot f$ is nilpotent if and only if $f(x)=0$. We write $\F$, $\Fone$ and $\Ftwo$ for the sets of operators of finite rank, of rank one and of rank at most two, $\None$ for the set of rank-one nilpotents, and $\C^{*}=\C\setminus\{0\}$. For $M\subseteq X$ we put $M^{\perp}=\{f\in X^{*}:f|_{M}=0\}$; $J:X\to X^{**}$ is the canonical embedding and $T^{*}$ is the adjoint of $T\in\BX$. For $f\in X^{*}$ and
$S\in\BX$, $f\circ S$ denotes the functional $y\mapsto f(Sy)$; between two operators on $X$, the symbol $\circ$ always denotes the Jordan product.

\begin{lemma}\label{lem:values}
Let $T\in\BX$.
\begin{enumerate}[\rm(i)]
\item\label{lv:fin} If $1\le\rank T<\infty$, then $\asc(T)=\dsc(T)\in[1,\rank T+1]$.
\item\label{lv:rk2} Let $1\le\rank T<\infty$ and $V=\ran T$. If $T|_{V}$ is invertible, then $\theta(T)=1$. If $\rank T=2$ and $T|_{V}$ is not invertible, then $\theta(T)=3$ when $T|_{V}$ is nilpotent and nonzero, and $\theta(T)=2$ otherwise.
\item\label{lv:sq} $\theta(T^{2})=\lceil\theta(T)/2\rceil$, with $\lceil\infty/2\rceil=\infty$.
\end{enumerate}
\end{lemma}

\begin{proof}
(\ref{lv:fin}) As $\dim X=\infty$, $T$ is neither injective nor surjective, so $\theta(T)\ge1$. The subspaces $\ran T^{n}$, $n\ge1$, of the
$(\rank T)$-dimensional space $\ran T$ decrease, hence $d=\dsc(T)\le\rank T+1$. Since $M=\ran T^{d}$ is finite dimensional and
$T(M)=M$, $T|_{M}$ is injective; thus $T^{d+1}y=0$ implies $T^{d}y=0$, that is, $\asc(T)\le d$. Hence both indices are finite, and therefore equal. 

(\ref{lv:rk2}) Note that $T(V)\subseteq V$. If $T|_{V}$ is invertible, then $\ran T^{2}=T(V)=V=\ran T$ and $\ker T^{2}=\ker T$, so $\theta(T)=1$ by (\ref{lv:fin}). Let $\rank T=2$. If $T|_{V}$ is nilpotent and nonzero, then $(T|_{V})^{2}=0$, whence $T^{3}=0\neq T^{2}$ and $\theta(T)=3$. If $T|_{V}=0$, then $T^{2}=0\neq T$ and $\theta(T)=2$. In the remaining case $T|_{V}$ has rank one and a nonzero eigenvalue $\mu$, and, with $V_{\mu}=\ker(T|_{V}-\mu)$, we get $\ran T^{3}=\ran T^{2}=T(V)=V_{\mu}\neq\ran T$; thus $\dsc(T)=2$, and (\ref{lv:fin}) applies.

(\ref{lv:sq}) We treat $\asc$; for $\dsc$ replace kernels by ranges and reverse the inclusions. We have $\ker T^{j}\subsetneq\ker T^{j+1}$ for $j<\asc(T)$, and the chain is constant from $\asc(T)$ on. Since $\ker(T^{2})^{n}=\ker T^{2n}$, we have $\ker T^{2n}=\ker T^{2n+2}$ if $2n\ge\asc(T)$, and $\ker T^{2n}\subsetneq\ker T^{2n+1}\subseteq\ker T^{2n+2}$ if $2n<\asc(T)$. Hence $\asc(T^{2})=\min\{n:2n\ge\asc(T)\}$.
\end{proof}

A map $U$ between complex vector spaces is \emph{$\rho$-semilinear}, where $\rho$ is a field automorphism of $\C$, if it is additive and $U(\lambda y)=\rho(\lambda)Uy$ for all $\lambda$ and $y$.

The next lemma collects three known facts. Assertion (a) is the classical relation $\asc(T^{*})=\dsc(T)$, $\dsc(T^{*})=\asc(T)$ for operators all of whose powers have closed range, which follows from the argument of \cite[Remark~3.7(a)]{Aiena}, and assertion (c) is well known when $U$ is a linear isomorphism. We include short proofs in the generality needed here.

\begin{lemma}\label{lem:adj}
\begin{enumerate}[\rm(a)]
\item $\theta(R^{*})=\theta(R)$ for every $R\in\F$.
\item If $T\in\BX$ is algebraic, then $\theta(T)=0$ if and only if $T$ is invertible, if and only if $\theta(T^{*})=0$.
\item Let $U:Y\to Z$ be a bijective semilinear map between complex vector spaces, and $R:Y\to Y$ a linear map. Then $URU^{-1}$ is linear, $\ker(URU^{-1})^{n}=U(\ker R^{n})$ and $\ran(URU^{-1})^{n}=U(\ran R^{n})$ for all $n$. In particular $\theta(URU^{-1})=\theta(R)$, where the ascent and the descent of a linear map are defined by the same formulas as for operators.
\end{enumerate}
\end{lemma}
\begin{proof}
(a) For $n\ge0$, the range of $R^{n}$ is closed, and so is that of $(R^{*})^{n}=(R^{n})^{*}$, being finite dimensional. Hence
$\ker(R^{*})^{n}=(\ran R^{n})^{\perp}$ and $\ker R^{n}={}^{\perp}\ran(R^{*})^{n}$, which give $\asc(R^{*})=\dsc(R)$ and 
$\asc(R)=\dsc(R^{*})$, as in \cite[Remark~3.7(a)]{Aiena}. Since $\asc(R)=\dsc(R)$ by Lemma \ref{lem:values}(\ref{lv:fin}) (the case $R=0$ is trivial), all four indices coincide, and (a) follows.

(b) $T^{*}$ is algebraic, and it is invertible if and only if $T$ is; now recall that an algebraic operator is injective if and only if it is
surjective, if and only if it is invertible. 

(c) This follows from $(URU^{-1})^{n}=UR^{n}U^{-1}$.
\end{proof}

We shall use the following result on locally linearly dependent operators \cite[Lemma~2.4]{LST} (see also \cite{HP1}): \emph{if $A,B\in\BX$ and $Bx\in\spn\{x,Ax\}$ for every $x\in X$, then $B\in\spn\{\Id,A\}$.}  We also need the following classical fact, known in the literature as Kaplansky’s theorem on locally algebraic operators \cite[Theorem~4.2.7]{aupetit-algebric}.

\begin{lemma}\label{lem:localg}
Let $A\in\BX$ and $n\ge1$ be such that $x,Ax,\dots,A^{n}x$ are linearly
dependent for every $x\in X$. Then $A$ is algebraic.
\end{lemma}

The following computation is the basis of all that follows.

\begin{lemma}\label{lem:tri}
Let $N=x\ot f\in\None$ and $S\in\BX$. Then $\asc(N\circ S)=\dsc(N\circ S)$ and
$$\theta(N\circ S)=
\begin{cases}
1&\text{if } f(Sx)\neq0 \text{ or } N\circ S=0,\\
2&\text{if } f(Sx)=f(S^{2}x)=0 \text{ and } N\circ S\neq0,\\
3&\text{if } f(Sx)=0\neq f(S^{2}x).
\end{cases}$$
In particular, $\theta(N\circ S)\neq1$ if and only if $NSN=0\neq N\circ S$.
\end{lemma}

\begin{proof}
Put $R=N\circ S=v\ot f+x\ot s$, where $v=Sx$ and $s=f\circ S$, and let $a=f(Sx)$, $c=f(S^{2}x)$. Then $f(x)=0$, $f(v)=s(x)=a$ and $s(v)=c$, so that 
\begin{equation}\label{eq:R2}
R^{2}=aR+c\,x\ot f,\qquad R(x\ot f)=(x\ot f)R=a\,x\ot f .
\end{equation}
If $a=0$, then $R^{3}=c\,(x\ot f)R=0$, so $R$ is nilpotent of nilindex $3$, $2$ or $1$ according as $c\neq0$, $c=0\neq R$, or $R=0$, and $\theta(R)$ equals this nilindex. If $a\neq0$, then \eqref{eq:R2} yields $R^{3}=aR^{2}+ac\,x\ot f=2aR^{2}-a^{2}R$, i.e. $R(R-a\Id)^{2}=0$; thus $0$ is a simple root of the minimal polynomial of the finite-rank operator $R$, and $\theta(R)=1$, since $\ker R^{2}=\ker R$, $\ran R^{2}=\ran R$ and $\theta(R)\ge1$ by Lemma \ref{lem:values}(\ref{lv:fin}). Since $R=0$ forces $a=0$, the three cases are exhaustive, and $NSN=aN$.
\end{proof}

\begin{corollary}\label{cor:NR}
Let $N=x\ot f\in\None$ and $R=u\ot g\in\Fone$. Then $\theta(N\circ R)=2$ if exactly one of $NR$ and $RN$ vanishes, and $\theta(N\circ R)=1$ otherwise. In particular, $N\circ M=0$ for every $M\in\None$ having the same range or the same kernel as $N$.
\end{corollary}

\begin{proof}
We have $NR=f(u)\,x\ot g$, $RN=g(x)\,u\ot f$, $f(Rx)=g(x)f(u)$ and $f(R^{2}x)=g(u)g(x)f(u)$; apply Lemma \ref{lem:tri}. If $M=u\ot g\in\None$ has range $\C x$ or kernel $\ker f$, then $f(u)=g(x)=0$.
\end{proof}

%%%%%%%%%%%%%%%%%%%%%%%%%%%%%%%%%%%%%%%%%%%%%%%%%%%%%%%%%%%%%%%%%%%%%%%%%%%%
\section{Characterizations by Jordan products}\label{sec:jordan}

\begin{lemma}\label{lem:zero}
Let $A\in\BX$.
\begin{enumerate}[\rm(a)]
\item $A=0$ if and only if $\theta(A\circ N)=1$ for every $N\in\None$.
\item $A\in\C^{*}\Id$ if and only if $\theta(A)=0$ and $\theta(A\circ N)=2$ for every $N\in\None$.
\end{enumerate}
\end{lemma}

\begin{proof}
(a) Let $A\neq0$. If $A=\lambda\Id$, then $\theta(A\circ N)=\theta(2\lambda N)=2$ for $N\in\None$. Otherwise choose $x$ with $x,Ax$ independent and $f\neq0$ vanishing on $\spn\{x,Ax\}$. Then $N=x\ot f\in\None$, $f(Ax)=0$, and $(N\circ A)y=f(y)Ax+f(Ay)x\neq0$ if $f(y)\neq0$; so $\theta(N\circ A)\in\{2,3\}$ by Lemma \ref{lem:tri}.

(b) Necessity is clear. Conversely, $\theta(A)=0$ means that $A$ is injective ($\theta=\asc$) or surjective ($\theta=\dsc$). If $x,Ax$ are independent and $f\neq0$ vanishes on $\spn\{x,Ax\}$, then $N=x\ot f\in\None$ and $\theta(A\circ N)=2$ force $f(A^{2}x)=0$ by Lemma \ref{lem:tri}. By the Hahn--Banach theorem $A^{2}x\in\spn\{x,Ax\}$ for every $x$, so $A^{2}=aA+b\Id$ by \cite[Lemma~2.4]{LST}. Suppose that $A\notin\C\Id$. If $b=0$, then $A(A-a\Id)=(A-a\Id)A=0$, and the injectivity or surjectivity of $A$ gives $A=a\Id$, a contradiction. Hence $b\neq0$, $A$ is invertible and the roots of $t^{2}-at-b$ are nonzero. We exhibit $N\in\None$ with
$\theta(A\circ N)=1$, which is a contradiction.

If the roots coincide, say with $\lambda$, then $M=A-\lambda\Id$ satisfies $M^{2}=0\neq M$. Take $w$ with $v=Mw\neq0$, and $g\in X^{*}$ with $g(v)=1$, $g(w)=0$. For $N=w\ot g$, the operator $A\circ N=2\lambda\,w\ot g+v\ot g+w\ot(g\circ M)$ maps $X$ into
$V=\spn\{v,w\}$, and $(A\circ N)v=v+2\lambda w$, $(A\circ N)w=w$. Thus $(A\circ N)|_{V}$ is invertible, and $\theta(A\circ N)=1$ by Lemma \ref{lem:values}(\ref{lv:rk2}).

If the roots $\lambda_{1}\neq\lambda_{2}$ are distinct, then $A=\mu\Id+\nu P$ with $P$ a nontrivial idempotent, $\mu=\lambda_{1}\neq0$ and $\nu=\lambda_{2}-\lambda_{1}\neq0$. Take $x_{1}\in\ran P\setminus\{0\}$, $x_{2}\in\ker P\setminus\{0\}$ and $f_{1},f_{2}\in X^{*}$ with $f_{1}|_{\ker P}=0$, $f_{1}(x_{1})=1$, $f_{2}|_{\ran P}=0$, $f_{2}(x_{2})=-1$, and put $N=x\ot f$ with $x=x_{1}+x_{2}$, $f=f_{1}+f_{2}$. Then $N\in\None$ and $A\circ N=2\mu\,x\ot f+\nu\,x_{1}\ot f+\nu\,x\ot f_{1}$ maps $X$ into $V=\spn\{x_{1},x_{2}\}$, with $(A\circ N)x_{1}=(2\mu+2\nu)x_{1}+(2\mu+\nu)x_{2}$ and $(A\circ N)x_{2}=-(2\mu+\nu)x_{1}-2\mu x_{2}$. The determinant of
$(A\circ N)|_{V}$ is $\nu^{2}\neq0$, and again $\theta(A\circ N)=1$.
\end{proof}

The next lemma replaces the assumption on $\varphi(\Id)$ used in \cite{HP1}. Its hypothesis involves only operators of rank at most two.

\begin{lemma}\label{lem:unit}
Let $W\in\BX\setminus\{0\}$ satisfy
\begin{equation}\label{eq:half}
\Bigl\lceil\tfrac{\theta(R\circ W)}{2}\Bigr\rceil
=\Bigl\lceil\tfrac{\theta(R)}{2}\Bigr\rceil\qquad(R\in\Ftwo).
\end{equation}
Then $W\in\C^{*}\Id$.
\end{lemma}

\begin{proof}
If $x\neq0$, $f\neq0$ and $f(x)=f(Wx)=0$, then $N=x\ot f\in\None$ satisfies $\theta(N)=2$, so $\theta(N\circ W)\le2$ by \eqref{eq:half} and $f(W^{2}x)=0$ by Lemma \ref{lem:tri}. As in the proof of Lemma \ref{lem:zero}(b), $W^{2}=aW+b\Id$ for some $a,b\in\C$. Suppose that $W\notin\C\Id$; in each of the following cases we find $R\in\Ftwo$ violating \eqref{eq:half}.

(a) $b=0$ and $\rank W\ge2$. Choose $x$ with $x,Wx$ independent. As $W=a\Id$ on $\ran W$, we have $x\notin\ran W$; since $\rank W\ge2$, it follows that $Wy\notin\spn\{x,Wx\}$ for some $y$. Take $f\in X^{*}$ with $f(x)=1$, $f(Wx)=0$ and $f(Wy)=1$. Then $f\circ W\neq0$ and $f\circ W\notin\C f$, as $(f\circ W)(x)=0\neq f(x)$. Hence $R=x\ot f$ has $\theta(R)=1$, while $Q=R\circ W=Wx\ot f+x\ot(f\circ W)$ is given by
$$
Qz=f(z)Wx+f(Wz)x \qquad (z\in X).
$$
Since $f(W^2x)=af(Wx)=0$, we get 
$$Qx=f(x)Wx+f(Wx)x=Wx \quad\text{and}\quad QWx=f(Wx)Wx+f(W^2x)x=0.$$
Hence, for all $z\in X$,
$$
Q^2z=f(z)QWx+f(Wz)Qx=f(Wz)Wx, \quad Q^3z=f(Wz)QWx=0,
$$
while $Q^{2}y=f(Wy)Wx=Wx\neq0$. Thus $Q^3=0\neq Q^2$, so $Q$ is nilpotent of nilindex $3$ and $\theta(R\circ W)=3$.

(b) $b=0$ and $W=w\ot\omega$ has rank one. Choose $r_{1},r_{2},r_{3}\in\ker\omega$ with $w,r_{1},r_{2},r_{3}$ independent, and
$g_{1},g_{2}\in X^{*}$ with $g_{i}(r_{j})=\delta_{ij}$ $(j=1,2,3)$ and $g_{i}(w)=0$. Let $R=r_{2}\ot g_{1}+r_{3}\ot g_{2}$, that is,
$$
Rz=g_1(z)r_2+ g_2(z)r_3 \qquad (z\in X).
$$
Then, $Rr_{1}=r_{2}$, $Rr_{2}=r_{3}$ and $Rr_{3}=0$. Hence, $R^2z=g_1(z)Rr_2+g_2(z)Rr_3= g_1(z)r_3$ and $R^3z=g_1(z)Rr_3=0$ for all $z\in X$. Thus $R^2\neq 0= R^3$. So $\theta(R)=3$, whereas $R\circ W=Rw\ot\omega+w\ot(\omega\circ R)=0$ and $\theta(R\circ W)=1$.

(c) $b\neq0$ and $t^{2}-at-b$ has a double root $\lambda$. Then $\lambda\neq0$ and $W=\lambda\Id+N_{0}$ with $N_{0}^{2}=0\neq N_{0}$. Take $w$ with $v_{0}=N_{0}w\neq0$ and $y\in\ker N_{0}\setminus\C v_{0}$; such $y$ exists because $\ran N_{0}\subseteq\ker N_{0}$, and $\ker N_{0}$ is a hyperplane if $\rank N_{0}=1$. Applying $N_{0}$ to a linear relation shows that $w,v_{0},y$ are independent; choose $f_{1},f_{2}\in X^{*}$ with  
$$f_{1}(w)=0,\ f_{1}(v_{0})=1,\ f_{1}(y)=0,\quad f_{2}(w)=\tfrac{1}{4\lambda^{2}},\ f_{2}(v_{0})=-\tfrac1\lambda,\ f_{2}(y)=1,$$
and let $S=w\ot f_{1}+v_{0}\ot f_{2}$ and $R_{\nu}=S\circ(\nu\Id+N_{0})$ for $\nu\in\C$. Since $S$ maps $X$ into the
$N_{0}$-invariant space $V=\spn\{w,v_{0}\}$, so does $R_{\nu}$, and from $Sw=\frac{1}{4\lambda^{2}}v_{0}$, $Sv_{0}=w-\frac1\lambda v_{0}$, $Sy=v_{0}$ we get
\begin{equation}\label{eq:Rnu}
R_{\nu}w=w+\Bigl(\frac{\nu}{2\lambda^{2}}-\frac1\lambda\Bigr)v_{0},\quad
R_{\nu}v_{0}=2\nu w+\Bigl(1-\frac{2\nu}{\lambda}\Bigr)v_{0},\quad
R_{\nu}y=2\nu v_{0}.
\end{equation}
For $\nu\neq0$ we obtain $\ran R_{\nu}=V$, and $R_{\nu}|_{V}$ has trace $2-2\nu/\lambda$ and determinant $1-\nu^{2}/\lambda^{2}$. In particular $R_{\lambda}=S\circ W$ is nilpotent and nonzero on $V$, so $\theta(S\circ W)=3$, whereas $S|_{V}$ has determinant
$-1/(4\lambda^{2})\neq0$, so $\theta(S)=1$ (Lemma \ref{lem:values}(\ref{lv:rk2})). Take $R=S$.

(d) $b\neq0$ and $t^{2}-at-b$ has distinct roots $d\neq e$. They are nonzero, and $X=E\oplus E'$ with $E=\ker(W-d\Id)$ and $E'=\ker(W-e\Id)$; both summands are nonzero since $W\notin\C\Id$, and we may assume $\dim E\ge2$. Choose independent $e_{1},e_{2}\in E$, $e_{3}\in E'\setminus\{0\}$ and $h_{1},h_{2},h_{3}\in X^{*}$ with $h_{i}(e_{j})=\delta_{ij}$, $h_{1},h_{2}$ vanishing on $E'$ and $h_{3}$ vanishing on $E$; thus $h_{j}\circ W=d_{j}h_{j}$ with $d_{1}=d_{2}=d$, $d_{3}=e$. Then $R=(e_{2}-e_{1})\ot h_{1}+(e_{3}-e_{1})\ot(h_{2}+h_{3})$ maps $X$ into $V=\spn\{e_{1},e_{2},e_{3}\}$ and $Re_1= e_2 -e_1$, $R(e_2 -e_1)= e_3 - e_2$ and $R(e_3 - e_2) = 0$, so $\theta(R)=3$. As $V$ and $V'=\bigcap_{j}\ker h_{j}$ are $W$-invariant and $R|_{V'}=0$, the operator
$R\circ W$ vanishes on $V'$ and leaves $V$ invariant; its matrix on $V$ in the basis $(e_{1},e_{2},e_{3})$ is
$$\begin{pmatrix}-2d&-2d&-(d+e)\\ 2d&0&0\\ 0&d+e&2e\end{pmatrix},$$
with determinant $-2d(d-e)^{2}\neq0$. Hence $\theta(R\circ W)=1$ by Lemma \ref{lem:values}(\ref{lv:rk2}).
\end{proof}

\begin{lemma}\label{lem:witness}
Let $A\in\BX$ and $x_{1},x_{2}\in X$, put $y_{i}=Ax_{i}$, and assume that $y_{1}\neq0$, $y_{2}\notin\spn\{x_{1},x_{2},y_{1},Ay_{1},Ay_{2}\}$ and $x_{1}\notin\spn\{x_{2},y_{1},y_{2},Ay_{1},Ay_{2}\}$. Then there is $T\in\Ftwo$ such that $A\circ T$ is nilpotent and $(A\circ T)^{3}\neq0$; in particular $\theta(A\circ T)\ge4$.
\end{lemma}

\begin{proof}
Choose $\xi,\eta\in X^{*}$ with $\xi(y_{2})=\eta(x_{1})=1$ such that $\xi$ vanishes at $x_{1}$, $x_{2}$, $y_{1}$, $Ay_{1}$, $Ay_{2}$ and $\eta$ vanishes at $x_{2}$, $y_{1}$, $y_{2}$, $Ay_{1}$, $Ay_{2}$, and let $T=x_{1}\ot\xi+x_{2}\ot\eta$.
Then 
$$A\circ T=y_{1}\ot\xi+y_{2}\ot\eta+x_{1}\ot(\xi\circ A)+x_{2}\ot(\eta\circ A)$$
maps $X$ into $\spn\{x_{1},x_{2},y_{1},y_{2}\}$ such that  $(A\circ T)x_2=x_1$, $(A\circ T)x_1=y_2$, $(A\circ T)y_2=y_1$ and
$(A\circ T)y_1=0$. Hence $A\circ T$ is nilpotent and $(A\circ T)^{3}x_{2}=y_{1}\neq0$, so that its nilindex, which equals
$\theta(A\circ T)$, is at least $4$.
\end{proof}

\begin{proposition}\label{prop:rank}
Let $A\in\BX$.
\begin{enumerate}[\rm(a)]
\item $\rank A\le1$ if and only if $1\le \theta(A\circ T)\le 3$ for every $T\in\BX$.
\item If $\theta(A)=2$ and $\rank A\ge 2$, then $\theta(A\circ R)\ge 4$ for some $R\in\Ftwo$.
\end{enumerate}
\end{proposition}

\begin{proof}
If $\rank A\le1$, then $\rank(A\circ T)\le2$ and $1\le\theta(A\circ T)\le3$ by Lemma \ref{lem:values}(\ref{lv:fin}) and $\theta(0)=1$. Now, assume that $\rank A\ge2$. We find $T\in\BX$ with $A\circ T$ nilpotent and $(A\circ T)^{3}\neq0$, and $T\in\Ftwo$ if
$\theta(A)=2$; this proves (a) and (b).

If $x,Ax,\dots,A^{5}x$ are independent for some $x$, Lemma \ref{lem:witness} applies with $x_{2}=x$ and $x_{1}=A^{3}x$. Otherwise, $A$ is algebraic according to Lemma \ref{lem:localg}. Let $t^{m}q(t)$, $q(0)\neq0$, be its minimal polynomial, $X_{0}=\ker A^{m}$ and $X_{1}=\ker q(A)$. Then $X=X_{0}\oplus X_{1}$ with closed $A$-invariant summands, $A_{0}=A|_{X_{0}}$
is nilpotent, $A_{1}=A|_{X_{1}}$ is invertible and $\theta(A)=\max \{\theta(A_0), \theta(A_1)\} =\max \{ m, 0\}=m$ (if $X_{1}=\{0\}$, then $A$ is nilpotent; if $X_{0}=\{0\}$, then $m=0$ and $A$ is invertible); so $\theta(A)=2$ means $m=2$, that is, $A_{0}\neq0=A_{0}^{2}$. We distinguish three cases.

Case 1: $\dim X_{0}=\infty$ and $A_{0}\neq0$. Since $\dim X_{0}\le m\dim\ker A_{0}$, $\ker A_{0}$ is infinite dimensional. If
$A_{0}^{2}\neq0$, take $x\in X_{0}$ with $A^{2}x\neq0$ and put $u=Ax$. If $A_{0}^{2}=0$, take $x\in X_{0}$ with $Ax\neq0$ and, as $\rank A\ge2$, $u\in X_{0}\cup X_{1}$ with $Au\notin\C Ax$. In both cases, put $F=\spn\{x,Ax,A^{2}x,u,Au,A^{2}u\}$, pick $z\in\ker A_{0}$ with $z\notin F$, and apply Lemma \ref{lem:witness} with $x_{1}=u+z$ and $x_{2}=x$, so that $$y_{1}=Au\neq0,\quad y_{2}=Ax,\quad Ay_{1}=A^{2}u,\quad Ay_{2}=A^{2}x .$$
Since $x_{2}$, $y_{1}$, $y_{2}$, $Ay_{1}$, $Ay_{2}$ and $u$ lie in $F$, while $z\notin F$, we have
$$x_{1}\notin\spn\{x_{2},y_{1},y_{2},Ay_{1},Ay_{2}\}.$$
Moreover, if $Ax=a(u+z)+w$ with $w\in F$ and $a\in\C$, then $a=0$ because $z\notin F$. Hence the hypotheses of Lemma \ref{lem:witness} reduce to $$Ax\notin\spn\{x,A^{2}x,Au,A^{2}u\}.$$ If $u=Ax$, this holds because the nonzero vectors among $x,Ax,A^{2}x,A^{3}x$ are independent. Let $A_{0}^{2}=0$, so that $A^{2}x=0$. If $u\in X_{0}$, then also $A^{2}u=0$; applying $A$ to a relation $Ax=\gamma x+\delta Au$ gives $\gamma Ax=0$, so $\gamma=0$ and $Ax=\delta Au$, against $Au\notin\C Ax$. If $u\in X_{1}$, let $P$ be the projection onto $X_{0}$ along $X_{1}$. Applying $P$ to a relation $Ax=\gamma x+\delta Au+\varepsilon A^{2}u$ gives $Ax=\gamma x$, which is impossible, as $A^{2}x=0\neq Ax$.

Case 2: $\dim X_{0}=\infty$ and $A_{0}=0$. Then $\theta(A)\neq2$ and $\dim X_{1}=\rank A\ge2$. Take independent $z_{1},z_{2}\in X_{0}$ and $v_{1},v_{2}\in X_{1}$. It follows that there exist $\zeta_{1},\zeta_{2}\in X_{0}^{*}$, and $\omega\in X_{1}^{*}$ such that $\zeta_{i}(z_{j})=\delta_{ij}$, $\omega(v_{1})=0$, $\omega(v_{2})=1$. Put $K=z_{1}\ot\omega$ and $L=v_{1}\ot\zeta_{1}+v_{2}\ot\zeta_{2}$. For $$T=\begin{pmatrix}0&KA_{1}^{-1}\\ A_{1}^{-1}L&0\end{pmatrix}$$
we obtain that $$AT=\begin{pmatrix}0&0\\ A_1A_{1}^{-1}L&0\end{pmatrix}=\begin{pmatrix}0&0\\ L&0\end{pmatrix} \;\text{ and
}\;
TA=\begin{pmatrix}0&KA_1^{-1}A_1\\ 0&0\end{pmatrix}=\begin{pmatrix}0&K\\ 0&0\end{pmatrix}.$$
Then $$A\circ T=\begin{pmatrix}0&K\\ L&0\end{pmatrix}.$$ So it acts as $L$ on $X_0$ and as $K$ on $X_1$. This yields that
\begin{equation}\label{equ4}
\begin{cases}
(A\circ T)z_2 = L z_2 = v_2\\
(A\circ T)v_2 = K v_2 = z_1\\
(A\circ T)z_1 = L z_1 = v_1\\
(A\circ T)v_1 = K v_1 = 0.
\end{cases}
\end{equation}
Since the range of $A\circ T$ is contained in $\spn\{z_{1},v_{1},v_{2}\}$ and satisfies \eqref{equ4}, the nilindex of $A\circ T$ is at least $4$, and hence $\theta(A\circ T)\geq 4$.

Case 3: $\dim X_{0}<\infty$. Then some primary component $Y=\ker(A-\lambda\Id)^{\ell}$ of $X_{1}$ ($\lambda\neq0$ a root of $q$ of
multiplicity $\ell$) is infinite dimensional. Since $(A-\lambda\Id)|_{Y}$ is nilpotent of nilindex at most $\ell$, we have
$\dim Y\le\ell\dim\ker(A-\lambda\Id)$, as in Case 1; hence $\ker(A-\lambda\Id)$ is infinite dimensional. If $\theta(A)\neq2$, write
$X=Y\oplus Y'$, $Y'$ being the sum of $X_{0}$ and the other primary components. It follows that $A=A|_{Y} \oplus A|_{Y'}$, with $A|_Y = \lambda I +M$ and $M$ nilpotent. Consider on $\mathcal B(Y)$ the map $$\Phi(S)= A_{Y}S+SA_{Y},$$ with $A_{Y}=A|_{Y}$. Clearly $\Phi(S)=2\lambda S+\Psi(S)$ with $\Psi(S)=MS+SM$, and $\Psi$ is nilpotent on $\mathcal B(Y)$; hence $\Phi$ is invertible. For $N\in\mathcal B(Y)$ nilpotent of nilindex $4$, put $S_0 = \Phi^{-1}(N)$ with $S_{0}\in\mathcal B(Y)$. Then $$A\circ(S_{0}\oplus0)= \Phi(S_0)\oplus 0=N\oplus0,$$ which is nilpotent with $N^3 \neq 0$. If $\theta(A)=2$, take $x_{1}\in X_{0}$ with $x_{2}=Ax_{1}\neq0$ so $Ax_{2}=0$. Pick independent $w,z\in\ker(A-\lambda\Id)$. Since the vectors $x_1, x_2, w, z$ are independent, we can find $f,g\in X^{*}$ such that
\begin{gather*}
f(x_{1})=f(w)=1,\qquad f(x_{2})=f(z)=0,\\
g(x_{1})=g(x_{2})=g(w)=0,\qquad g(z)=\tfrac{1}{2\lambda}.
\end{gather*}
For $R=x_{1}\ot f+w\ot g\in\Ftwo$, we have
$$A\circ R=x_{2}\ot f+\lambda\,w\ot g+x_{1}\ot(f\circ A)
+w\ot(g\circ A).$$ It follows that
\begin{equation}\label{equ5}
\begin{cases}
(A\circ R)z = w,\\
(A\circ R)w = \lambda x_1 + x_2,\\
(A\circ R)x_1 = x_2,\\
(A\circ R)x_2 = 0.
\end{cases}
\end{equation}
Since the range of $A\circ R$ is contained in $\spn\{x_{1},x_{2},w\}$, \eqref{equ5} shows that $A\circ R$ is nilpotent, and
$(A\circ R)^{3}z=(A\circ R)(\lambda x_{1}+x_{2})=\lambda x_{2}\neq0$; hence $\theta(A\circ R)\ge4$.
\end{proof}

%-----------------------------------------------
%%%%%%%%%%%%%%%%%%%%%%%%%%%%%%%%%%%%%%%%%%%%%%%%%%%%%%%%%%%%%%%%%%%%%%%%%%%%

\section{Rank-one nilpotents}\label{sec:sim}

For $N,M\in\None$ we write $N\sim M$ if $N$ and $M$ have the same range or the same kernel. For $N=x\ot f\in\None$ let
 $$W_{N}=\{S\in\BX:\ \theta(N\circ S)=3\} =\{S\in\BX:\ f(Sx)=0\neq f(S^{2}x)\},$$ 
 the equality being Lemma \ref{lem:tri}; in particular $W_{N}$ does not depend on $\theta$.

\begin{lemma}\label{lem:sim}
For linearly independent $N,M\in\None$ the following are equivalent:
\begin{enumerate}[\rm(i)]
\item $N\sim M$;
\item there is $K\in\None\setminus(\C N\cup\C M)$ with $\theta(K\circ S)\neq1$ for all $S\in W_{N}\cap W_{M}$;
\item there is $K\in\None\setminus(\C N\cup\C M)$ with $\theta(K\circ S)\neq1$ for all $S\in W_{N}\cap W_{M}\cap\Ftwo$.
\end{enumerate}
\end{lemma}

\begin{proof}
(i)$\Rightarrow$(ii). If $N=x\ot f$ and $M=x\ot g$, let $K=x\ot(f+g)$; if $N=x\ot f$ and $M=u\ot f$, let $K=(x+u)\ot f$. In both cases
$K=N+M\in\None\setminus(\C N\cup\C M)$. Let $S\in W_{N}\cap W_{M}$. In the first case $KSK=(f+g)(Sx)K=0$, and $K\circ S\neq0$ because $Sx\notin\C x$ (otherwise $f(S^{2}x)=0$). In the second case $KSK=(f(Sx)+f(Su))K=0$, and $K\circ S=0$ would force $S(x+u)=\mu(x+u)$ and $f\circ S=-\mu f$ for some $\mu$, whence $f(S^{2}x)=-\mu f(Sx)=0$, which is impossible. By Lemma
\ref{lem:tri}, $\theta(K\circ S)\neq1$.

(ii)$\Rightarrow$(iii) is trivial.

(iii)$\Rightarrow$(i). Suppose $N\not\sim M$, write $N=x\ot f$, $M=u\ot g$ (so $x,u$ are independent and $f,g$ are independent), and let $K=v\ot h\in\None\setminus(\C N\cup\C M)$. It suffices to find $S\in\Ftwo$ with $f(Sx)=g(Su)=0$ and $f(S^{2}x)\,g(S^{2}u)\,h(Sv)\neq0$: then $S\in W_{N}\cap W_{M}$ and $\theta(K\circ S)=1$ by Lemma \ref{lem:tri}.

Let first $v=c_{1}x+c_{2}u$ and $h=sf+tg$. Then $(sc_{2},tc_{1})\neq(0,0)$: if $sc_{2}=tc_{1}=0$, then either $s=0$, so $t\neq0$, $c_{1}=0$ and $K\in\C M$, or $c_{2}=0$, so $c_{1}\neq0$, $t=0$ and $K\in\C N$. Choose $a,b\in X$ with $f(a)=0$, $g(a)=1$, $f(b)=1$, $g(b)=0$ and $x,u,a,b$ independent (modify solutions by vectors of $\ker f\cap\ker g$), $\tau\in\C^{*}$ with $sc_{2}\tau+tc_{1}\neq0$, and $k,\ell \beta\in X^{*}$ with $k(x)=k(b)=1$, $k(u)=k(a)=0$, $\ell(x)=\ell(b)=0$, $\ell(u)=\tau$, $\ell(a)=1$. For $S=a\ot k+b\ot\ell$ we have $Sx=a$, $Su=\tau b$, $Sa=b$, $Sb=a$, hence
$f(Sx)=g(Su)=0$, $f(S^{2}x)=1$, $g(S^{2}u)=\tau$ and $h(Sv)=tc_{1}+sc_{2}\tau\neq0$.

Otherwise $v\notin\spn\{x,u\}$ or $h\notin\spn\{f,g\}$. Since $\ker f\cap\ker g$ is infinite dimensional and $h$ does not vanish on it if
$h\notin\spn\{f,g\}$, we can choose $p\in\ker f\cap\ker g$ and $w\in X$ with $f(w)g(w)h(w)\neq0$, $x,u,p,w$ independent, $v\notin\spn\{x,u,p,w\}$ if $v\notin\spn\{x,u\}$, and $h(p)\neq0$ if $h\notin\spn\{f,g\}$. For $a_{1},a_{2}\in\C^{*}$ take $k,\ell\in X^{*}$ with $k(x)=a_{1}$, $k(u)=a_{2}$, $k(p)=k(w)=0$, $\ell(x)=\ell(u)=\ell(w)=0$, $\ell(p)=1$, and in addition $k(v)=0$, $\ell(v)=1$ if $v\notin\spn\{x,u\}$. For $S=p\ot k+w\ot\ell$ we get $Sx=a_{1}p$, $Su=a_{2}p$, $Sp=w$, $Sw=0$, so $f(Sx)=g(Su)=0$, $f(S^{2}x)=a_{1}f(w)\neq 0 $ and $g(S^{2}u)=a_{2}g(w)\neq 0$. If $v\notin\spn\{x,u\}$, then $h(Sv)=h(w)\neq 0$; if $v=c_{1}x+c_{2}u$, then $h(Sv)=(c_{1}a_{1}+c_{2}a_{2})h(p)\neq 0$ for a suitable choice of $a_{1},a_{2}$.
\end{proof}

For $N\in\None$ let $[N]=\C^{*}N$, and let $\mathcal N=\{[N]:N\in\None\}$. Since $x\ot f=u\ot g\neq0$ forces $u\in\C x$ and $g\in\C f$, the range and the kernel of $N$ depend only on $[N]$, and $\sim$ is a relation on $\mathcal N$. Let $\PX$ and $\PXs$ be the projective spaces of $X$ and $X^{*}$, with points $[x]$ and $[f]$. The \emph{pencils}
 $$\mathcal P_{x}=\{[x\ot g]:\ g\neq0,\ g(x)=0\},\qquad 
\mathcal Q_{f}=\{[y\ot f]:\ y\neq0,\ f(y)=0\}$$
have at least two elements each, as $(\C x)^{\perp}$ and $\ker f$ are infinite dimensional, and $\mathcal P_{x}\neq\mathcal Q_{g}$ for all $x,g$. A \emph{clique} is a subset of $\mathcal N$ any two elements of which are related by $\sim$; maximal cliques are taken with respect to inclusion. Expressions such as $\tau[f](\sigma[x])=0$ or $[\sigma[x]\ot\tau[f]]$ below are computed with arbitrary representatives.

\begin{lemma}\label{lem:cliques}
\begin{enumerate}[\rm(a)]
\item The maximal cliques of $\mathcal N$ are the pencils $\mathcal P_{x}$, $[x]\in\PX$, and $\mathcal Q_{f}$, $[f]\in\PXs$. Distinct pencils of the same kind are disjoint, and $\mathcal P_{x}\cap\mathcal Q_{f}$ equals $\{[x\ot f]\}$ if $f(x)=0$ and is empty otherwise.
\item Let $\Phi$ be a bijection of $\mathcal N$ such that $[N]\sim[M]$ if and only if $\Phi[N]\sim\Phi[M]$. Then either
\begin{enumerate}[\rm(i)]
\item there are bijections $\sigma$ of $\PX$ and $\tau$ of $\PXs$ with $\Phi(\mathcal P_{x})=\mathcal P_{\sigma[x]}$ and
$\Phi(\mathcal Q_{f})=\mathcal Q_{\tau[f]}$; in this case $f(x)=0$ if and only if $\tau[f](\sigma[x])=0$, and $\Phi[x\ot f]=[\sigma[x]\ot\tau[f]]$ whenever $f(x)=0$; or
\item there are bijections $\sigma:\PX\to\PXs$ and $\tau:\PXs\to\PX$ with $\Phi(\mathcal P_{x})=\mathcal Q_{\sigma[x]}$ and
$\Phi(\mathcal Q_{f})=\mathcal P_{\tau[f]}$; in this case $f(x)=0$ if and only if $\sigma[x](\tau[f])=0$, and $\Phi[x\ot f]=[\tau[f]\ot\sigma[x]]$ whenever $f(x)=0$.
\end{enumerate}
\end{enumerate}
\end{lemma}
\begin{proof}
(a) The intersection statements are clear, and pencils are cliques. If $[u\ot g]\notin\mathcal P_{x}$ were related to every element of
$\mathcal P_{x}$, then, as $u\notin\C x$, $g$ would be proportional to every nonzero $h\in(\C x)^{\perp}$, which is absurd; so $\mathcal P_{x}$, and likewise $\mathcal Q_{f}$, is maximal. Conversely, a maximal clique $\mathcal C$ has two distinct elements $[x\ot f]$, $[u\ot g]$, and exactly one of $u\in\C x$, $g\in\C f$ holds; say $u=x$. For $[v\ot h]\in\mathcal C$ with $v\notin\C x$ we would get $h\in\C f\cap\C g=\{0\}$; hence $\mathcal C\subseteq\mathcal P_{x}$, and $\mathcal C=\mathcal P_{x}$. The case $g\in\C f$ gives $\mathcal C=\mathcal Q_{f}$. 

(b) $\Phi$ permutes the maximal cliques. Suppose that $\Phi(\mathcal P_{x})$ is a range pencil and $\Phi(\mathcal P_{y})$ a kernel
pencil for some $[x]\neq[y]$. Choose $f\neq0$ with $f(x)=f(y)=0$. Then $\Phi(\mathcal Q_{f})$ meets $\Phi(\mathcal P_{x})$ and
$\Phi(\mathcal P_{y})$ and differs from both, so by (a) it can be neither a range pencil nor a kernel pencil, a contradiction. Hence all
$\Phi(\mathcal P_{x})$ are of the same kind, and, by the same argument with the roles of the two kinds of pencils interchanged (choose $x\neq0$ with $f(x)=g(x)=0$), so are all $\Phi(\mathcal Q_{f})$. These two kinds differ, since $\Phi$ maps the set of maximal cliques onto itself. Thus $\Phi$ either maps range pencils onto range pencils and kernel pencils onto kernel pencils, or interchanges the two families; this defines $\sigma$ and $\tau$ as in (i) or (ii), respectively. If $f(x)=0$, then $[x\ot f]$ is the only element of
$\mathcal P_{x}\cap\mathcal Q_{f}$, so $\Phi[x\ot f]$ is the only element of $\Phi(\mathcal P_{x})\cap\Phi(\mathcal Q_{f})$, which is
$\mathcal P_{\sigma[x]}\cap\mathcal Q_{\tau[f]}$ in case (i) and $\mathcal Q_{\sigma[x]}\cap\mathcal P_{\tau[f]}$ in case (ii); by (a), this gives the stated relations. The converse implications follow by applying the same argument to $\Phi^{-1}$.
\end{proof}

The \emph{distinguished hyperplanes} of $\PX$ are the sets $\mathbb P(\ker f)$, $f\in X^{*}\setminus\{0\}$, and those of $\PXs$ are the sets $\mathbb P((\C x)^{\perp})$, $x\in X\setminus\{0\}$.

\begin{lemma}\label{lem:proj}
Let $\mathcal X,\mathcal Y\in\{X,X^{*}\}$ and let $\sigma:\mathbb P(\mathcal X)\to\mathbb P(\mathcal Y)$ be a bijection mapping
the distinguished hyperplanes of $\mathbb P(\mathcal X)$ onto those of $\mathbb P(\mathcal Y)$. Then there is a semilinear bijection
$U:\mathcal X\to\mathcal Y$ with $\sigma[z]=[Uz]$ for all $z\in\mathcal X\setminus\{0\}$.
\end{lemma}

\begin{proof}
In both projective spaces, a point lies on the line through two distinct points $p,q$ if and only if it lies in every distinguished hyperplane
containing $p$ and $q$. In $\PX$ this is the Hahn--Banach theorem; in $\PXs$, if $h\notin\spn\{f,g\}$, then $y\mapsto(f(y),g(y),h(y))$ maps $X$ onto $\C^{3}$, so some $x$ satisfies $f(x)=g(x)=0\neq h(x)$. Since $\sigma$ and $\sigma^{-1}$ preserve incidence with distinguished hyperplanes, $\sigma$ maps lines onto lines, and the fundamental theorem of projective geometry \cite{Baer} provides $U$, because $\dim\mathcal X\ge3$.
\end{proof}

The continuity of the semilinear maps obtained in this way cannot be derived from additivity, as in \cite{BS}. For maps $X\to X$ which, together with their inverses, carry closed hyperplanes onto closed hyperplanes, it is classical \cite{FL}; we need a version that also covers maps $X^{*}\to X$, where the relevant hyperplanes of $X^{*}$ are weak$^{*}$-closed.

\begin{lemma}\label{lem:autocont}
Let $\mathcal Y,\mathcal Z$ be complex Banach spaces, let $\mathcal M\subseteq\mathcal Y^{*}$ be a closed subspace separating the points of $\mathcal Y$, and let $y_{n}\in\mathcal Y$, $m_{n}\in\mathcal M$ $(n\ge1)$ satisfy $m_{k}(y_{n})=\delta_{kn}$. Let $U:\mathcal Y\to\mathcal Z$ be a $\rho$-semilinear bijection such that $\rho\circ m\circ U^{-1}\in\mathcal Z^{*}$ for all $m\in\mathcal M$ and $\rho^{-1}\circ g\circ U\in\mathcal M$ for all $g\in\mathcal Z^{*}$. Then $\rho$ is the identity or the complex conjugation, and $U$ and $U^{-1}$ are bounded.
\end{lemma}
\begin{proof}
If $\rho$ is bounded on a disc $\{|\lambda|\le\varepsilon\}$, then $|\rho(\lambda)|=|\rho(j\lambda)|/j$ shows that $\rho$ is continuous, hence the identity on $\mathbb R$; as $\rho(i)^{2}=-1$, $\rho$ is the identity or the conjugation. Otherwise choose $b_{n}\in\C$ with
$|b_{n}|\,\|m_{n}\|\le2^{-n}$ and $|\rho(b_{n})|\ge n(1+\|Uy_{n}\|)$. Then $m=\sum_{n}b_{n}m_{n}\in\mathcal M$ and $G=\rho\circ m\circ U^{-1}$ is bounded, so $|\rho(b_{n})|=|G(Uy_{n})|\le\|G\|\,\|Uy_{n}\|$ for all $n$, which is impossible. Thus $U$ is real-linear. If $y_{k}\to y$ and $Uy_{k}\to z$, then for every $g\in\mathcal Z^{*}$ the functional $g\circ U=\rho\circ(\rho^{-1}\circ g\circ U)$ is continuous, so $g(z)=g(Uy)$; hence $z=Uy$, and $U$ is bounded by the closed graph theorem. If $z_{k}\to z$ and $U^{-1}z_{k}\to y$, then $m(U^{-1}z_{k})=\rho^{-1}((\rho\circ m\circ U^{-1})(z_{k}))\to m(U^{-1}z)$ for $m\in\mathcal M$, so $m(y)=m(U^{-1}z)$, and $y=U^{-1}z$ because $\mathcal M$ separates points.
\end{proof}

%%%%%%%%%%%%%%%%%%%%%%%%%%%%%%%%%%%%%%%%%%%%%%%%%%%%%%%%%%%%%%%%%%%%%%%%%%%%
\section{Proofs of the main results}\label{sec:proof}

The following two lemmas are used in the last step of the proof.

\begin{lemma}\label{lem:asym}
\begin{enumerate}[\rm(a)]
\item If $X$ is reflexive, there is $T\in\BX$ with $\asc(T)=0<\asc(T^{*})$.
\item If $T\in\BX$ is bounded below and not surjective, then $\dsc(T)=\infty$ and $\dsc(T^{*})=0$.
\item If $T\in\BX$ is surjective and not injective, then $\dsc(T)=0$ and $\dsc(T^{*})=\infty$.
\end{enumerate}
\end{lemma}

\begin{proof}
(a) There are a closed infinite-dimensional separable subspace $E$ and a closed subspace $E_{1}$ with $X=E\oplus E_{1}$: take $E=X$ if $X$ is separable, and otherwise use the theorem of Lindenstrauss \cite{Lin} that every separable subspace of a reflexive space lies in a separable complemented subspace. Let $(e_{n})$ be dense in $E$ and $g_{n}\in E^{*}$ with $\|g_{n}\|=1$, $g_{n}(e_{n})=\|e_{n}\|$; then $(g_{n})$ separates the points of $E$, since $g_{n}(e)=0$ for all $n$ and $e_{n_{j}}\to e$ give $\|e_{n_{j}}\|=|g_{n_{j}}(e_{n_{j}}-e)|\to0$. Let $(z_{n},h_{n})$ be a biorthogonal sequence in $E\times E^{*}$ with $\|z_{n}\|=1$, and $Se=\sum_{n\ge1}2^{-n}g_{n}(e)z_{n+1}$. Then $S\in\mathcal B(E)$ is injective (apply $h_{m+1}$) and $h_{1}\circ S=0$. With
$P_{E}$ the projection onto $E$ along $E_{1}$, the operator $T=S\oplus\Id_{E_{1}}$ is injective, while $T^{*}(h_{1}\circ P_{E})=h_{1}\circ S\circ P_{E}=0\neq h_{1}\circ P_{E}$.

(b), (c) It follows from \cite[Lemma~3.2(ii)]{Aiena} that an injective operator with finite descent is surjective; and, by the closed range theorem \cite{Conway}, $T$ is bounded below if and only if $T^{*}$ is surjective, and $T$ is surjective if and only if $T^{*}$ is bounded below. In (b), $T$ is injective and not surjective, so $\dsc(T)=\infty$, while $\dsc(T^{*})=0$. In (c), $T^{*}$ is injective and not surjective (otherwise $T$ would be bounded below, hence injective), so $\dsc(T^{*})=\infty$, while $\dsc(T)=0$.
\end{proof}

\begin{lemma}\label{lem:twoforms}
Let $k:\BX\to\C^{*}$ be a map.
\begin{enumerate}[\rm(a)]
\item If $A:X\to X$ is an invertible bounded linear or conjugate-linear operator, then the map $T\mapsto k(T)\,ATA^{-1}$ satisfies \eqref{eq:main} for $\theta=\asc$ and for $\theta=\dsc$.
\item Let $C:X^{*}\to X$ be an invertible bounded linear or conjugate-linear operator, and let $\varphi(T)=k(T)\,CT^{*}C^{-1}$ $(T\in\BX)$. Then $\varphi$ satisfies \eqref{eq:main} if and only if $\theta(T^{*})=\theta(T)$ for all $T\in\BX$. Moreover, $\varphi$ does not have the form \eqref{eq:form}, and if $X$ is reflexive and $k\equiv1$, then $\varphi$ is an additive bijection of $\BX$.
\end{enumerate}
\end{lemma}

\begin{proof}
(a) Here $\varphi(T)\circ\varphi(S)=k(T)k(S)\,A(T\circ S)A^{-1}$, and $\theta(\varphi(T)\circ\varphi(S))=\theta(T\circ S)$ by Lemma
\ref{lem:adj}(c).

(b) Since $(TS)^{*}=S^{*}T^{*}$, we have $\varphi(T)\circ\varphi(S)=k(T)k(S)\,C(T\circ S)^{*}C^{-1}$, so that $\theta(\varphi(T)\circ\varphi(S))=\theta((T\circ S)^{*})$ by Lemma \ref{lem:adj}(c). Hence \eqref{eq:main} holds if $\theta(R^{*})=\theta(R)$ for all $R\in\BX$. Conversely, \eqref{eq:main} with $S=\Id$ gives $\theta(T^{*})=\theta((2T)^{*})=\theta(2T)=\theta(T)$. Suppose that $\varphi(T)=k'(T)\,ATA^{-1}$ for all $T$, with $A$ and $k'$ as in \eqref{eq:form}. Fix $x\in X\setminus\{0\}$ and linearly independent
$f_{1},f_{2}\in(\C x)^{\perp}$, and let $N_{i}=x\ot f_{i}$. Since $N_{i}^{*}g=g(x)f_{i}$ for $g\in X^{*}$, the range of $\varphi(N_{i})$ is
$\C\,Cf_{i}$, whereas the range of $k'(N_{i})AN_{i}A^{-1}$ is $\C Ax$. Hence $Cf_{1}$ and $Cf_{2}$ are linearly dependent, which is impossible, since $C$ is injective and semilinear. Finally, if $k\equiv1$, then $\varphi$ is additive and injective, and it is surjective if $X$ is reflexive, because every $U\in\mathcal B(X^{*})$ is then the adjoint of $J^{-1}U^{*}J$.
\end{proof}

\begin{proof}[Proof of Theorems \ref{thm:main} and \ref{thm:desc}]
By Lemma \ref{lem:twoforms}(a), every map of the form \eqref{eq:form} satisfies \eqref{eq:main} for both indices. Conversely, let
$\theta\in\{\asc,\dsc\}$, and let $\varphi$ satisfy \eqref{eq:main} and $\Ftwo\subseteq\varphi(\BX)$. No assumption on $X$ is made.

\smallskip\noindent\textit{Step 1: $\varphi(0)=0$, and $\varphi(T)=0$ only for $T=0$.} For every $S$, $\theta(\varphi(0)\circ\varphi(S))=\theta(0)=1$. As $\None\subseteq\varphi(\BX)$, Lemma \ref{lem:zero}(a) gives $\varphi(0)=0$. If $\varphi(T)=0$, then $\theta(T\circ S)=1$ for all $S$, and $T=0$.

\smallskip\noindent\textit{Step 2: If $\rank\varphi(T)\le1$, then $\rank T\le1$.} By Proposition \ref{prop:rank}(a),
$1\le\theta(T\circ S)=\theta(\varphi(T)\circ\varphi(S))\le3$ for all $S$; apply Proposition \ref{prop:rank}(a) again.

\smallskip\noindent\textit{Step 3: $\varphi(\Id)\in\C^{*}\Id$ and $\theta(\varphi(T))=\theta(T)$ for all $T$.} Let $W=\varphi(\Id)$; then
$W\neq0$ by Step 1. For $R\in\Ftwo$ choose $T$ with $\varphi(T)=R$. Taking $S=\Id$ and $S=T$ in \eqref{eq:main}, and using $T\circ\Id=2T$, $R\circ R=2R^{2}$ and Lemma \ref{lem:values}(\ref{lv:sq}), we get $\theta(R\circ W)=\theta(T)$ and $\lceil\theta(R)/2\rceil=\theta(R^{2})=\theta(T^{2})=\lceil\theta(T)/2\rceil$. Thus $W$ satisfies \eqref{eq:half }, and $W=c\Id$ with $c\neq0$ by Lemma
\ref{lem:unit}. Now $S=\Id$ in \eqref{eq:main} gives $\theta(2c\varphi(T))=\theta(2T)$, that is,
\begin{equation}\label{eq:pt}
\theta(\varphi(T))=\theta(T)\qquad(T\in\BX).
\end{equation}

\smallskip\noindent\textit{Step 4: $\varphi(\None)=\None$; $\varphi(T)\in\None$  only if $T\in\None$; and $\varphi(T)\in\C^{*}\Id$ if and only if $T\in\C^{*}\Id$.} A rank-one operator $R$ satisfies $\theta(R)=2$ if $R\in\None$ and $\theta(R)=1$ otherwise (by the nilpotent case recalled in Section \ref{sec:intro} and Lemma \ref{lem:values}(\ref{lv:rk2})). Hence $\varphi(T)\in\None$ implies $T\in\None$, by Steps 1, 2 and \eqref{eq:pt}; as $\None\subseteq\varphi(\BX)$, it follows that $\None\subseteq\varphi(\None)$. Conversely, let
$N\in\None$ and $B=\varphi(N)$. Then $\theta(B)=2$ and, writing $R=\varphi(S)$ for $R\in\Ftwo$, $\theta(B\circ R)=\theta(N\circ S)\le3$ by Proposition \ref{prop:rank}(a); so $\rank B\le1$ by Proposition \ref{prop:rank}(b), and $B\in\None$. If $T\in\C^{*}\Id$, then
$\theta(\varphi(T))=0$, and every $N\in\None$ is of the form $\varphi(S)$ with $S\in\None$, so $\theta(\varphi(T)\circ N)=\theta(T\circ S)=2$; thus $\varphi(T)\in\C^{*}\Id$ by Lemma \ref{lem:zero}(b). Conversely, if $\varphi(T)\in\C^{*}\Id$, then $\theta(T)=0$ and
$\theta(T\circ N)=\theta(\varphi(T)\circ\varphi(N))=\theta(\varphi(N))=2$ for $N\in\None$, so $T\in\C^{*}\Id$.

\smallskip\noindent\textit{Step 5: For $N,M\in\None$, $N\in\C M$ if and only if $\varphi(N)\in\C\varphi(M)$.} We first show that, for $N,M\in\None$, 
\begin{equation}\label{eq:dep}
N\in\C M\iff\theta(N\circ S)=\theta(M\circ S)\ \ \text{for all } S\in\None.
\end{equation}
Let $N=x\ot f$ and $M=u\ot g$ satisfy the right-hand side. If $x,u$ were independent, then for $h\in X^{*}$ with $h(x)=0\neq h(u)$ and
$z\in\ker f\cap\ker g\cap\ker h\setminus\{0\}$, Corollary \ref{cor:NR} would give $\theta(N\circ(z\ot h))=1\neq2=\theta(M\circ(z\ot h))$. So we may assume $u=x$. If $f,g$ were independent, then for $z$ with $f(z)=0\neq g(z)$ and $h$ with $h(z)=0\neq h(x)$ (note that $x,z$ are independent, as $g(x)=0$), we would get $\theta(N\circ(z\ot h))=2\neq1=\theta(M\circ(z\ot h))$. This proves
\eqref{eq:dep}. If $N\in\C M$, then $\theta(\varphi(N)\circ\varphi(S))=\theta(N\circ S)=\theta(M\circ S)=\theta(\varphi(M)\circ\varphi(S))$ for all $S$; since $\varphi(\None)=\None$, \eqref{eq:dep} gives $\varphi(N)\in\C\varphi(M)$. If $\varphi(N)\in\C\varphi(M)$, then $\theta(N\circ S)=\theta(M\circ S)$ for all $S$ by \eqref{eq:main}, and $N\in\C M$.

\smallskip\noindent\textit{Step 6: $\varphi|_{\None}$ preserves $\sim$ in both directions.} Let $N,M\in\None$ be independent; then so are $\varphi(N),\varphi(M)$, by Step 5. Assume $N\sim M$ and let $K$ be as in Lemma \ref{lem:sim}(ii). By Steps 4 and 5, $K'=\varphi(K)\in\None\setminus(\C\varphi(N)\cup\C\varphi(M))$. If $R=\varphi(S)\in W_{\varphi(N)}\cap W_{\varphi(M)}\cap\Ftwo$, then $\theta(N\circ S)=\theta(M\circ S)=3$, so $S\in W_{N}\cap W_{M}$ and $\theta(K'\circ R)=\theta(K\circ S)\neq1$; by Lemma \ref{lem:sim}(iii), $\varphi(N)\sim\varphi(M)$. Conversely, assume $\varphi(N)\sim\varphi(M)$, let $K'$ be as in Lemma \ref{lem:sim}(ii) for $(\varphi(N),\varphi(M))$ and write $K'=\varphi(K)$; then $K\in\None\setminus(\C N\cup\C M)$ by Steps 4 and 5. For $S\in W_{N}\cap W_{M}\cap\Ftwo$, \eqref{eq:main} gives $\varphi(S)\in W_{\varphi(N)}\cap W_{\varphi(M)}$, hence $\theta(K\circ S)=\theta(K'\circ\varphi(S))\neq1$, and $N\sim M$ by Lemma \ref{lem:sim}(iii).

\smallskip\noindent\textit{Step 7: Spatial form on $\None$.} By Steps 4--6, $\Phi[N]=[\varphi(N)]$ is a well-defined bijection of $\mathcal N$ preserving $\sim$ in both directions. Fix a biorthogonal sequence $(x_{n},f_{n})$ in $X\times X^{*}$; it exists by an inductive use of the Hahn--Banach theorem. We apply Lemma \ref{lem:cliques}(b).

\emph{Case} (i). As $\sigma$ is surjective, the relation $f(x)=0\Leftrightarrow\tau[f](\sigma[x])=0$ means that $\sigma(\mathbb P(\ker f))=\mathbb P(\ker\tau[f])$ for $f\neq0$; since $\tau$ is bijective, $\sigma$ permutes the distinguished hyperplanes of $\PX$. By
Lemma \ref{lem:proj}, $\sigma[x]=[Ax]$ for a $\rho$-semilinear bijection $A:X\to X$. Then $A(\ker f)=\ker\tau[f]$, so the linear functional $\rho\circ f\circ A^{-1}$ has the closed kernel $\ker\tau[f]$ and belongs to $\C^{*}\tau[f]\subseteq X^{*}$. Conversely, each $g\in X^{*}\setminus\{0\}$ represents some $\tau[f]$, so $\rho^{-1}\circ g\circ A\in\C^{*}f\subseteq X^{*}$. By Lemma \ref{lem:autocont} (with $\mathcal Y=\mathcal Z=X$, $\mathcal M=X^{*}$, $y_{n}=x_{n}$, $m_{n}=f_{n}$), $\rho$ is the identity or the conjugation and $A$ is bounded with bounded inverse. Since $ANA^{-1}=Ax\ot(\rho\circ f\circ A^{-1})$ for $N=x\ot f$, we obtain 
\begin{equation}\label{eq:spatial1} 
\varphi(N)\in\C^{*}ANA^{-1}\qquad(N\in\None).
\end{equation}

\emph{Case} (ii). As $\tau$ is surjective, the relation $f(x)=0\Leftrightarrow\sigma[x](\tau[f])=0$ means that  $\tau(\mathbb P((\C x)^{\perp}))=\mathbb P(\ker\sigma[x])$ for $x\neq0$; so $\tau$ maps the distinguished hyperplanes of $\PXs$ onto those of $\PX$, and $\tau[f]=[Cf]$ for a $\rho$-semilinear bijection $C:X^{*}\to X$ by Lemma \ref{lem:proj}. For $x\in X$ the linear functional
$\ell_{x}=\rho\circ Jx\circ C^{-1}$, $y\mapsto\rho((C^{-1}y)(x))$, has kernel $C((\C x)^{\perp})=\ker\sigma[x]$ if $x\neq0$, so
$\ell_{x}\in\C^{*}\sigma[x]\subseteq X^{*}$. Conversely, each $g\in X^{*}\setminus\{0\}$ represents some $\sigma[x]$, so
$\rho^{-1}\circ g\circ C\in\C^{*}Jx\subseteq J(X)$. Lemma \ref{lem:autocont} (with $\mathcal Y=X^{*}$, $\mathcal Z=X$, $\mathcal M=J(X)$, $y_{n}=f_{n}$, $m_{n}=Jx_{n}$) shows that $\rho$ is the identity or the conjugation and that $C$ is bounded with bounded inverse. Moreover, $X$ is reflexive: for $\Lambda\in X^{**}$, the functional $g=\rho\circ\Lambda\circ C^{-1}$ lies in $X^{*}$, hence $\Lambda=\rho^{-1}\circ g\circ C\in J(X)$. Since $CN^{*}C^{-1}=Cf\ot\ell_{x}$ for $N=x\ot f$, we obtain 
\begin{equation}\label{eq:spatial2}
\varphi(N)\in\C^{*}CN^{*}C^{-1}\qquad(N\in\None).
\end{equation}
For a related statement, see \cite[Proposition~2.13]{HP2}; the argument above is self-contained and yields, in addition, the reflexivity of $X$ in Case (ii).

\smallskip\noindent\textit{Step 8: Normalization.} Let $\Gamma(T)=ATA^{-1}$ in Case (i) and $\Gamma(T)=CT^{*}C^{-1}$ in Case (ii). Then $\Gamma$ is a $\rho$-semilinear bijection of $\BX$ (in Case (ii) because $X$ is reflexive, so that every $U\in\mathcal B(X^{*})$ is the adjoint of $J^{-1}U^{*}J$), with $\Gamma(\Id)=\Id$ and $\Gamma(T\circ S)=\Gamma(T)\circ\Gamma(S)$. By Lemma \ref{lem:adj}, $\theta(\Gamma(R))=\theta(R)$ for $R\in\F$, and, for algebraic $T$, $\theta(\Gamma(T))=0$ if and only if $\theta(T)=0$. Put $\psi=\Gamma^{-1}\circ\varphi$. By Steps 1 and 4, \eqref{eq:spatial1},
\eqref{eq:spatial2}, \eqref{eq:main} and \eqref{eq:pt}:
\begin{enumerate}[\rm(P1)]
\item $\psi(0)=0$, $\psi(T)\neq0$ for $T\neq0$, and $\psi(T)\in\C^{*}\Id$ if and only if $T\in\C^{*}\Id$;
\item $\psi(N)\in\C^{*}N$ for every $N\in\None$;
\item $\theta(\psi(S)\circ\psi(T))=\theta(S\circ T)$ for all $T$ and all $S$  with $\psi(S)\in\F$;
\item if $\psi(T)$ is algebraic, then $\theta(\psi(T))=0$ if and only if $\theta(T)=0$.
\end{enumerate}
Indeed, for (P3) note that $\varphi(S)\circ\varphi(T)=\Gamma(\psi(S)\circ\psi(T))$ with $\psi(S)\circ\psi(T)\in\F$, and for (P4) that
$\theta(T)=\theta(\varphi(T))=\theta(\Gamma(\psi(T)))$.

\smallskip\noindent\textit{Step 9: $\psi(T)\in\C\Id+\C T$ for every $T$, and $\psi(R)\in\C^{*}R$ for every $R\in\F\setminus\{0\}$.} Let $B=\psi(T)$. By (P2) and (P3), $\theta(N\circ B)=\theta(N\circ T)$ for $N\in\None$. Call $x_{0}$ \emph{bad} if $Bx_{0}\notin\spn\{x_{0},Tx_{0}\}$. For a bad $x_{0}$ and any $f$ with $f(x_{0})=f(Tx_{0})=0\neq f(Bx_{0})$, put $N=x_{0}\ot f$. Lemma \ref{lem:tri} gives $\theta(N\circ B)=1$, hence $\theta(N\circ T)=1$ and, as $f(Tx_{0})=0$, $N\circ T=0$; that is, $Tx_{0}=\lambda x_{0}$ and $f\circ T=-\lambda f$, where $\lambda$ depends only on $x_{0}$. As $Tx_{0}\in\C x_{0}$, the admissible $f$ are the elements of
$(\C x_{0})^{\perp}$ outside the hyperplane $\{f\in(\C x_{0})^{\perp}:f(Bx_{0})=0\}$ of $(\C x_{0})^{\perp}$ (proper, since $Bx_{0}\notin\C x_{0}$), so they span $(\C x_{0})^{\perp}$; hence $\ran(T+\lambda\Id)\subseteq\C x_{0}$, i.e. $T=-\lambda\Id+x_{0}\ot h$ for some $h\in X^{*}$ (possibly $0$) with $h(x_{0})=2\lambda$. If $\lambda=0$, then $T\in\None\cup\{0\}$ and $B\in\C T$ by (P1), (P2), contradicting badness; so $\lambda\neq0\neq h$. A bad vector $x_{1}\notin\C x_{0}$ would give $-\lambda\Id+x_{0}\ot h=-\lambda'\Id+x_{1}\ot h'$ with $h,h'\neq0$, which is impossible (compare ranks, then ranges); hence every vector outside $\C x_{0}$ is good. Take $y,y'\in\ker h$ with $x_{0},y,y'$ independent. Since $Ty=-\lambda y$ and $T(y+x_{0})=-\lambda y+\lambda x_{0}$, and $y$, $y+x_{0}$ are good, we get $By\in\C y$ and $B(y+x_{0})\in\spn\{y,x_{0}\}$, so $Bx_{0}\in\spn\{y,x_{0}\}$; likewise $Bx_{0}\in\spn\{y',x_{0}\}$, whence $Bx_{0}\in\C x_{0}$, contradicting badness. Therefore $Bx\in\spn\{x,Tx\}$ for all $x$, and $B=u\Id+vT$ by \cite[Lemma~2.4]{LST}; if $T\notin\C\Id$, then $v\neq0$ by (P1).

Now let $R\in\F\setminus\{0\}$, so that $R\notin\C\Id$ and $\psi(R)=u\Id+vR$ with $v\neq0$. Choose $z\in\ker R\setminus\{0\}$ and
$g\in X^{*}\setminus\{0\}$ vanishing on $\ran R+\C z$. Then $N=z\ot g\in\None$ and $NR=RN=0$, so $N\circ\psi(R)=2uN$, and (P2), (P3) give $\theta(2uN)=\theta(N\circ R)=\theta(0)=1$. Since $\theta(N)=2$, $u=0$:
\begin{equation}\label{eq:finrank}
\psi(R)\in\C^{*}R\qquad(R\in\F\setminus\{0\}).
\end{equation}

\smallskip\noindent\textit{Step 10: $\psi(T)\in\C^{*}T$ for every $T\neq0$.} For $T\in\C^{*}\Id$ this is (P1). Let $T\notin\C\Id$; by Step 9, $\psi(T)=v(T-c\Id)$ with $v\neq0$, and we show $c=0$. By \eqref{eq:finrank} and (P3),
\begin{equation}\label{eq:test}
\theta(S\circ T)=\theta\bigl(S\circ(T-c\Id)\bigr)\qquad(S\in\F).
\end{equation}

(a) \emph{If $x,Tx$ are independent and $f(x)=1$, $f(Tx)=f(T^{2}x)=0$ for some $x,f$, then $c=0$.} Let $R=x\ot f$. If $f\circ T=0$, then $R\circ T=Tx\ot f$ is a nonzero nilpotent, so $\theta(R\circ T)=2$, while $R\circ(T-c\Id)=(Tx-2cx)\ot f$ with $f(Tx-2cx)=-2c$, so
$\theta(R\circ(T-c\Id))=1$ if $c\neq0$. If $f\circ T\neq0$, then $f\circ T\notin\C f$, so $R\circ T$ and $R\circ(T-c\Id)=R\circ T-2cR$ have
range $V=\spn\{x,Tx\}$. For $S\in\{T,T-c\Id\}$ the matrix of $(R\circ S)|_{V}$ in the basis $(x,Sx)$ is 
$$\begin{pmatrix}f(Sx)&f(S^{2}x)\\ 1&f(Sx)\end{pmatrix},\quad\text{namely}\quad 
\begin{pmatrix}0&0\\ 1&0\end{pmatrix}\ \text{ and }\
\begin{pmatrix}-c&c^{2}\\ 1&-c\end{pmatrix};$$
by Lemma \ref{lem:values}(\ref{lv:rk2}), $\theta(R\circ T)=3$, and $\theta(R\circ(T-c\Id))=2$ if $c\neq0$. In both cases \eqref{eq:test} forces $c=0$.

(b) \emph{$T$ nilpotent.} If $c\neq0$, then $\psi(T)$ is invertible and algebraic, so $\theta(T)=0$ by (P4), which is false for a nonzero nilpotent. 

(c) \emph{$T$ not algebraic of degree at most two.} By \cite[Lemma~2.4]{LST} some $x$ has $x,Tx,T^{2}x$ independent, and (a) applies.

(d) \emph{$T=\lambda\Id+N_{0}$ with $\lambda\neq0$ and $N_{0}^{2}=0\neq N_{0}$.} As $T$ is invertible, (P4) shows that the
algebraic operator $\psi(T)=v((\lambda-c)\Id+N_{0})$ is invertible, so $\mu=\lambda-c\neq0$. Let $V$, $S\in\F$ and $R_{\nu}=S\circ(\nu\Id+N_{0})$ be as in case (c) of the proof of Lemma \ref{lem:unit}, constructed from $\lambda$ and $N_{0}$. There $\theta(S\circ T)=\theta(R_{\lambda})=3$, while $R_{\mu}=S\circ(T-c\Id)$ has range $V$ and, by \eqref{eq:Rnu}, $\operatorname{tr}(R_{\mu}|_{V})=2-2\mu/\lambda=2c/\lambda$. If $c\neq0$, then $R_{\mu}|_{V}$ is not nilpotent and $\theta(S\circ(T-c\Id))\in\{1,2\}$ by Lemma \ref{lem:values}(\ref{lv:rk2}), contradicting \eqref{eq:test}.

(e) \emph{$T=\lambda_{1}(\Id-P)+\lambda_{2}P$ with $\lambda_{1}\neq\lambda_{2}$ and $P$ a nontrivial idempotent.} Choose $x_{1}\in\ran P\setminus\{0\}$, $x_{2}\in\ker P\setminus\{0\}$ and $h_{1},h_{2}\in X^{*}$ with $h_{1}|_{\ker P}=0$, $h_{2}|_{\ran P}=0$ and $h_{i}(x_{j})=\delta_{ij}$. Then $Tx_{i}=d_{i}x_{i}$ and $h_{i}\circ T=d_{i}h_{i}$, where $d_{1}=\lambda_{2}$ and $d_{2}=\lambda_{1}$. For a $2\times2$ matrix $M=(m_{ij})$ and $S_{M}=\sum_{i,j}m_{ij}\,x_{i}\ot h_{j}\in\F$, 
$$S_{M}\circ(T-c\Id)=\sum_{i,j}m_{ij}(d_{i}+d_{j}-2c)\,x_{i}\ot h_{j}.$$ 
An operator $\sum_{i,j}n_{ij}\,x_{i}\ot h_{j}$ maps $X$ into $\spn\{x_{1},x_{2}\}$, where it acts by the matrix $(n_{ij})$; by Lemma
\ref{lem:values}(\ref{lv:rk2}) and the nilpotent case recalled in Section \ref{sec:intro}, its index is $2$ if $(n_{ij})$ is nilpotent and nonzero, and $1$ otherwise. If $\lambda_{1}+\lambda_{2}=0$, the operator $S=x_{2}\ot h_{1}$ satisfies $S\circ T=0$, while
$S\circ(T-c\Id)=-2c\,x_{2}\ot h_{1}$ has index $2$ if $c\neq0$. If $\lambda_{1}+\lambda_{2}\neq0$, let 
$$M=\begin{pmatrix}\lambda_{1}&1\\ r&-\lambda_{2}\end{pmatrix},\qquad
r=-\frac{4\lambda_{1}^{2}\lambda_{2}^{2}}{(\lambda_{1}+\lambda_{2})^{2}}.$$
The matrix $(m_{ij}(d_{i}+d_{j}))$ has trace $0$, determinant $-4\lambda_{1}^{2}\lambda_{2}^{2}-(\lambda_{1}+\lambda_{2})^{2}r=0$ and $(1,2)$-entry $\lambda_{1}+\lambda_{2}\neq0$, so $\theta(S_{M}\circ T)=2$; the trace of $(m_{ij}(d_{i}+d_{j}-2c))$ is $2c(\lambda_{2}-\lambda_{1})$, so $\theta(S_{M}\circ(T-c\Id))=1$ if $c\neq0$. In both cases \eqref{eq:test}
gives $c=0$. 

Every non-scalar $T$ is covered by (b)--(e): if $T$ is algebraic of degree two, it is as in (b) or (d) when the root is double, and as in (e) when the roots are distinct.

\smallskip\noindent\textit{Conclusion.} By Step 10 and (P1), $\psi(T)=\kappa(T)T$ with $\kappa(T)\in\C^{*}$ for every $T$, so
$\varphi(T)=\Gamma(\kappa(T)T)=k(T)\Gamma(T)$ with $k(T)=\rho(\kappa(T))$. In Case (i) this is \eqref{eq:form}. In Case (ii), $X$ is reflexive (Step 7) and 
\begin{equation}\label{eq:formt}
\varphi(T)=k(T)\,CT^{*}C^{-1}\qquad(T\in\BX);
\end{equation}
in particular $\varphi(\Id)=k(\Id)\Id$, and \eqref{eq:main} with $S=\Id$, together with Lemma \ref{lem:adj}(c), gives
\begin{equation}\label{eq:sym}
\theta(T)=\theta\bigl(2k(T)k(\Id)\,CT^{*}C^{-1}\bigr)=\theta(T^{*})
\qquad(T\in\BX).
\end{equation}
For $\theta=\asc$ this contradicts Lemma \ref{lem:asym}(a); hence Case (ii) does not occur, $\varphi$ has the form \eqref{eq:form}, and Theorem \ref{thm:main} is proved. For $\theta=\dsc$, we have shown that $\varphi$ is as in (i) or (ii) of Theorem \ref{thm:desc}, the case (ii) occurring only if $X$ is reflexive. If $\BX$ contains a non-invertible operator $T$ which is bounded below or surjective, then $\dsc(T^{*})\neq\dsc(T)$ by Lemma \ref{lem:asym}(b),(c), and \eqref{eq:sym} shows that the case (ii) cannot occur. This proves Theorem \ref{thm:desc}.
\end{proof}

%%%%%%%%%%%%%%%%%%%
%\section{Concluding remarks}

\section*{Declarations}
\subsection*{Competing Interests}
The authors declare that they have no competing interests.

\subsection*{Funding}
Not applicable.

\subsection*{Author contributions}
All authors contributed equally to the formulation of the problem, the  development of the proofs, and the writing and revision of the manuscript. All authors read and approved the final manuscript.

\subsection*{Data availability}
Not applicable.

%%%%%%%%%%%%%%%%%%%%%%%%%%%%%%%%%%%%%%%%%%%%%%%%%%%%

\end{document}